\documentclass[reqno,10pt]{amsart}
\usepackage{amsmath}	
\usepackage{amssymb}	
\usepackage{amsthm}
\usepackage{booktabs}
\usepackage{amsfonts}
\usepackage{rotating}
\usepackage{latexsym}
\usepackage{mathrsfs}
\usepackage{tabularx}
\usepackage{pict2e}
\IfFileExists{nicematrix.sty}{\usepackage{nicematrix}}{}
\usepackage{lmodern}
\usepackage{xcolor}
\usepackage{float}   
\usepackage{graphicx}
\usepackage{placeins}
\usepackage[all]{xy}
\usepackage{tikz-cd}
\usepackage{tikz}
\usetikzlibrary{matrix,arrows}
\usepackage[colorlinks=true, citecolor=blue, urlcolor=blue, linkcolor=blue]{hyperref}        
 
\theoremstyle{plain} 
\newtheorem{thm}{Theorem}[section]
\newtheorem{lem}[thm]{Lemma}

\newtheorem{conj}[thm]{Conjecture}

\theoremstyle{definition} 
\newtheorem{defn}[thm]{Definition}

\newtheorem{rem}[thm]{Remark} 
\newtheorem{ex}[thm]{Example}

\makeatletter
\@namedef{subjclassname@2020}{%
  \textup{2020} Mathematics Subject Classification}
\makeatother

\makeatother

\newcommand{\ZN}{\mathbb{Z}}
\newcommand{\QN}{\mathbb{Q}}
\newcommand{\CN}{\mathbb{C}}
\newcommand{\PB}{\mathbb{P}}
\newcommand{\CO}{\mathcal{O}}
\newcommand{\CP}{\mathcal{P}}
\newcommand{\CE}{\mathcal{E}}

\newcommand{\DC}{\mathrm{D}^{\mathrm{b}}}
\newcommand{\CH}{\mathrm{CH}}
\newcommand{\NS}{\mathrm{NS}}
\newcommand{\Pic}{\mathrm{Pic}}
\newcommand{\Cl}{\mathrm{Cl}}
\newcommand{\RHom}{R\mathrm{Hom}}
\newcommand{\Hom}{\mathrm{Hom}}
\newcommand{\Ext}{\mathrm{Ext}}
\newcommand{\Cone}{\mathrm{Cone}}
\newcommand{\ch}{\mathrm{ch}}
\newcommand{\td}{\mathrm{td}}
\newcommand{\pr}{\mathrm{pr}}
\newcommand{\alg}{\mathrm{alg}}
\newcommand{\tr}{\mathrm{tr}}
\newcommand{\Gr}{\mathrm{Gr}}

\newcommand{\Mv}{\mathrm{v}}
\newcommand{\SO}{\mathcal{S}}
\newcommand{\im}{\mathrm{im}}

\allowdisplaybreaks

\numberwithin{equation}{section}

\begin{document}
\lefthyphenmin=2 \righthyphenmin=3\emergencystretch=1.5em
\title{On a conjecture of Orlov}

\author{Shihao Ma}
\author{Yuqi Tu}
\author{Song Yang}

\address{Center for Applied Mathematics and KL-AAGDM, Tianjin University, Weijin Road 92, Tianjin 300072, P. R. China}%
\email{shma@tju.edu.cn, yqt@tju.edu.cn, syangmath@tju.edu.cn}

\begin{abstract}
A conjecture of Orlov asserts that for any Fourier--Mukai equivalence between smooth projective varieties, 
after twisting the kernel by line bundles from two factors, the middle component of its Mukai vector induces an isomorphism of rational Chow motives. 
We prove that this conjecture holds for surfaces and construct a counterexample for every dimension at least three.
\end{abstract}

\date{\today}

\subjclass[2020]{Primary 14F08, 14C15; Secondary 14J32}
\keywords{Derived category, Fourier--Mukai functor, Chow motive, Calabi--Yau threefold, threefold flop}

\maketitle


\section{Introduction}

Throughout we work over the complex number field $\CN$.
The study of bounded derived categories of coherent sheaves on smooth projective varieties has become a central theme in  algebraic geometry. 
A fundamental question is which invariants of smooth projective varieties are preserved under derived equivalence.
Two smooth projective varieties are {\it derived equivalent} if there exists a $\CN$-linear exact equivalence between their bounded derived categories of coherent sheaves.
In \cite{Orl05}, Orlov proposed the following:

\begin{conj}[{\cite[Conjecture 1]{Orl05}}]\label{motive-conj}
If two smooth projective varieties are derived equivalent, then their rational Chow motives are isomorphic.
\end{conj}

By reconstruction theorem of Bondal–Orlov \cite{BO01}, Conjecture \ref{motive-conj} is true for smooth projective varieties with ample canonical or anti-canonical bundle.
The conjecture is also well known for curves.
It has been observed by Huybrechts \cite{Huy18} that Conjecture \ref{motive-conj} holds for smooth projective surfaces; see also Fu--Vial \cite{FV21}.
For certain higher dimension varieties, see for example   \cite{Lat18,Lat19,Lat20,Lat21,FV21,MSY26,FLMV26} etc.

On the other hand, by Orlov's famous representability theorem \cite{Orl97}, every derived equivalence between smooth projective varieties is a Fourier--Mukai equivalence whose kernel is unique up to isomorphism.
Assume that $X$ and $Y$ are smooth projective varieties of dimension $d$.
Let  
$$
\Phi_{\CP}: \DC(X)\xrightarrow{\ \simeq \ }\DC(Y),\;\; \CE\mapsto Rp_{\ast}(Lq^{\ast}(\CE) \otimes^{{\rm L}}\CP ) 
$$
be a Fourier--Mukai equivalence with kernel $\CP\in \DC(X\times Y)$, where $q: X\times Y\rightarrow X$ and $p: X\times Y\rightarrow Y$ are the projections. 
Then, the {\it Mukai vector} of $\CP$ has a decomposition by codimension as follows:
$$
\Mv(\CP):=q^{\ast}\sqrt{\td_{X}}\cdot \ch(\CP) \cdot  p^{\ast}\sqrt{\td_{Y}}=\sum_{i=0}^{2d}\Mv_{i}(\CP),
$$
where $\td_{X}$ and $\td_{Y}$ are Todd classes of $X$ and $Y$, respectively, and $\Mv_{i}(\CP)\in\CH^{i}(X\times Y)_{\QN}$.
The middle component $\Mv_{d}(\CP)$ induces a morphism $\Mv_{d}(\CP)_{\ast}:\mathfrak{h}(X)\rightarrow \mathfrak{h}(Y)$ of rational Chow motives.
In \cite{Orl05}, Orlov proved that if the support of $\CP$ has dimension $d$, then this morphism is an isomorphism.
In general, however, $\Mv_{d}(\CP)$ can fail to be invertible even on cohomology; see \cite[\S1.2]{Huy18}. 

For any line bundles $L\in\Pic(X)$ and $M\in\Pic(Y)$, set
$$
 \Mv_{L,M}(\CP):=\Mv_{d}(q^{\ast}L\otimes\CP\otimes p^{\ast}M).
$$
Note that the twisted kernel $\CP_{L,M}:=q^{\ast}L\otimes\CP\otimes p^{\ast}M$ also gives a Fourier--Mukai equivalence $\Phi_{q^{\ast}L\otimes\CP\otimes p^{\ast}M}: \DC(X)\xrightarrow{\ \simeq \ }\DC(Y)$. 
In \cite{Orl05}, Orlov proposed a refinement of Conjecture \ref{motive-conj} as follows.

\begin{conj}[{\cite[Conjecture 2]{Orl05}}]\label{kernel-conj}
Let $\Phi_{\CP}: \DC(X)\xrightarrow{\ \simeq \ }\DC(Y)$ be a Fourier--Mukai equivalence of smooth projective varieties. 
Then, there exist line bundles $L\in \Pic(X)$ and $M\in \Pic(Y)$ such that the induced morphism $\Mv_{L,M}(\CP)_{\ast}: \mathfrak{h}(X) \rightarrow \mathfrak{h}(Y)$ is an isomorphism.
\end{conj}

We first obtain the following:

\begin{thm}\label{mian-surface}
Conjecture \ref{kernel-conj} holds for every smooth projective surface.
\end{thm}

In higher dimension cases, however, Conjecture  \ref{kernel-conj} fails in general.
More precisely, the main result of this paper is stated as follows.

\begin{thm}\label{mainthm}
For every  $d\geq 3$, there exist non-isomorphic $d$-dimensional smooth projective varieties $X$ and $Y$ and a Fourier--Mukai equivalence $\Phi_{\CP}: \DC(X) \xrightarrow{ \ \simeq \ } \DC(Y)$ such that $\mathfrak{h}(X) \cong \mathfrak{h}(Y)$ and $\Mv_{L,M}(\CP)_{\ast}: \mathfrak{h}(X) \rightarrow \mathfrak{h}(Y)$ is not an isomorphism for any line bundles $L\in\Pic(X)$ and $M\in\Pic(Y)$.
\end{thm}

This also contains an example of derived equivalent Calabi--Yau threefolds whose rational Chow motives are isomorphic, but not as algebras; see Remark \ref{iso-ch-not-alg}.

The structure of this paper is organized as follows.
In Section \ref{prelim}, we recall some basic facts on Chow motives, Fourier--Mukai functors action on Chow groups,  Chow motives on surfaces and spherical twists on Calabi--Yau threefolds.  
Section \ref{proof-sec-thm1} proves Theorem \ref{mian-surface}.
Section \ref{Atiyah-flop-section} constructs an Atiyah flop of non-isomorphic Calabi--Yau threefolds.
In Section \ref{proof-sec-mainthm}, we construct spherical object on a Calabi--Yau threefold of the Atiyah flop in Section \ref{Atiyah-flop-section} and prove Theorem \ref{mainthm}.

\subsection*{Acknowledgments}
This work is partially supported by the National Natural Science Foundation of China (No. 12171351).

\subsection*{AI Declaration}
The authors used GPT as an auxiliary tool to explore and refine the mathematical arguments.
All AI-generated suggestions were verified and revised by the authors.
The authors wrote the manuscript and take full responsibility for the mathematical correctness and content of the work.


\section{Preliminaries}\label{prelim}

In this section, we recall some basic facts on Chow motives, Fourier--Mukai functors action on Chow groups,  Chow motives on surfaces and spherical twists on Calabi--Yau threefolds.  

\subsection{Chow motives}
We follow the convention and notation in \cite{MNP13}.
Let $R$ be a commutative ring. 
For a smooth projective variety $X$, we denote $\CH^{i}(X)_{R}:=\CH^{i}(X)\otimes_{\ZN}R$, where $\CH^{i}(X)$ is the Chow group of cycles of codimension $i$ modulo rational equivalence.

Let $X$, $Y$ and $Z$ be smooth projective varieties.
Given two correspondences $\Gamma\in\CH^{\ast}(X\times Y)_{R}$ and $\Gamma^{\prime}\in\CH^{\ast}(Y\times Z)_{R}$, their composition is defined by
$$
\Gamma^{\prime}\circ\Gamma: =p_{13\ast}(p_{12}^{\ast}\Gamma\cdot p_{23}^{\ast}\Gamma^{\prime}),
$$
where $\cdot$ is the intersection product on Chow groups and $p_{ij}$ denotes the projection from $X\times Y\times Z$ onto the $i$-th and $j$-th factors.

\begin{defn}
A {\it Chow motive} with coefficients in $R$ is a triple $M=(X,\pi,m)$, where $X$ is a smooth projective variety of dimension $d$, $\pi\in\CH^{d}(X\times X)_{R}$ is a projector, i.e., $\pi\circ \pi=\pi$ and $m\in\ZN$.
A {\it morphism of Chow motives} from $M=(X,\pi,m)$ to $N=(Y,\rho,n)$ is a correspondence $\Gamma\in\CH^{d+n-m}(X\times Y)_{R}$ such that
$$
\Gamma\circ \pi=\rho\circ\Gamma=\Gamma.
$$
The identity morphism of $M$ is given by $\pi$.
\end{defn}

The {\it Chow motive} of $d$-dimensional smooth projective variety $X$  with coefficients in $R$ is defined by 
$$
\mathfrak{h}(X)_{R}:=(X,[\Delta_X],0),
$$ 
where $\Delta_{X}\subset X\times X$ is the diagonal and $[\Delta_{X}]\in \CH^{d}(X\times X)_{R}$ denotes its cycle class.
For a Chow motive $M=(X,\pi,m)$ and an integer $n$, we use $M(n):=(X,\pi,m+n)$ to denote its $n$-th {\it Tate twist}. 

In the following, for simplicity, we denote by $\mathfrak{h}(X)$ the Chow motive of $X$ with rational coefficients and $\CH^{\ast}(X)$ the Chow group of $X$ with rational coefficients.

\begin{rem}
For smooth projective varieties $X$ and $Y$ of dimension $d$, we have
$$
\Hom(\mathfrak{h}(X),\mathfrak{h}(Y))=\CH^{d}(X\times Y)
\;\textrm{ and }\;
\CH^{j}(X)\cong\Hom(\mathbf{1}(-j),\mathfrak{h}(X)),
$$
where $\mathbf{1}:=\mathfrak{h}(\mathrm{Spec}\,\CN)=(\mathrm{Spec}\,\CN, \mathrm{id}, 0)$.
Under the latter identification, a correspondence $\Gamma\in\CH^{d}(X\times Y)$ acts on Chow groups by
$$
\Gamma_{\ast}:\CH^{j}(X)\rightarrow\CH^{j}(Y),
\;\; x\mapsto p_{\ast}(q^{\ast}x\cdot\Gamma),
$$
where $p:X \times Y \rightarrow Y$ and $q:X \times Y \rightarrow X$ are projections.
In particular, an isomorphism of Chow motives induces isomorphisms on all Chow groups.
\end{rem}

\subsection{Fourier--Mukai functors action on Chow groups}
For Fourier--Mukai functors, we mainly refer to \cite[Chapter 5]{Huy06}.
Let $X$ and $Y$ be smooth projective varieties of dimension $d$ and $\CP\in \DC(X\times Y)$.
Assume that the Fourier--Mukai functor $\Phi_{\CP}: \DC(X) \xrightarrow{ \ \simeq \ }\DC(Y)$ is an exact equivalence. 
Then, the Fourier--Mukai equivalence $\Phi_{\CP}$ induces isomorphisms on total Chow groups and total rational Betti cohomology as follows:
$$
\begin{aligned}
\Phi_{\CP}^{\CH} &: \CH^{\ast}(X) \xrightarrow{\ \simeq \ } \CH^{\ast}(Y),\;\; &x&\longmapsto p_{\ast}\big(q^{\ast}x \cdot \Mv(\CP)\big),\\
\Phi_{\CP}^{H}&: H^{\ast}(X,\QN) \xrightarrow{\ \simeq \ }  H^{\ast}(Y,\QN), \;\; &x&\longmapsto p_{\ast}\big(q^{\ast}x \cup {\rm cl}(\Mv(\CP))\big), 
\end{aligned}
$$
where $\cup$ is the cup product on cohomology groups and ${\rm cl}(\Mv(\CP))$ is the cohomology class of Mukai vertor.

For any line bundles $L\in \Pic(X)$ and $M\in \Pic(Y)$, set $\ell=c_{1}(L)$ and $m=c_{1}(M)$. 
Let $\CP_{L,M}:=q^{\ast}L\otimes\CP\otimes p^{\ast}M$ be the twisted kernel.
Then, the Mukai vector $\Mv(\CP_{L,M})= \Mv(\CP)e^{q^{\ast}\ell+p^{\ast}m}$ 
and $\Phi_{\CP_{L,M}}^{\CH}=e^{m}\Phi_{\CP}^{\CH}e^{\ell}$, 
where the exponentials act by multiplication.
For $x\in \CH^{j}(X)$,  since $q^{\ast}x$ has pure codimension $j$ and $p_{\ast}$ decreases codimension by $d$,
by the projection formula to $p$, we have
$$
\Mv_{L,M} (\CP)_{\ast}(x)
=\pr_{\CH^{j}(Y)}\bigl( p_{\ast} (q^{\ast}x \cdot \Mv(\CP_{L,M})) \bigr)
=\pr_{\CH^{j}(Y)}\bigl(e^{m}\Phi_{\CP}^{\CH}(e^{\ell} x)\bigr),
$$
where $\pr_{\CH^{j}(Y)}$ is the projection from $\CH^{\ast}(Y)$ to $\CH^{j}(Y)$.
Hence, we have
\begin{align}\label{middle-eq}
\Mv_{L,M} (\CP)_{\ast}: \CH^{j}(X) & \longrightarrow \CH^{j}(Y)\nonumber\\
x & \longmapsto \pr_{\CH^{j}(Y)}\bigl(e^{m}\Phi_{\CP}^{\CH}(e^{\ell} x)\bigr),
\end{align}
Likewise, since ${\rm cl}(\Mv_{i}(\CP))$ shifts the cohomological degree by $2(i-d)$, the similar formula holds on $H^{j}(X,\QN)$ by using $\Phi_{\CP}^{H}$ and projection to $H^{j}(Y,\QN)$.

\begin{rem}
We denote 
$$
\CH^{\geq j}(X):=\bigoplus_{k\geq j}\CH^{k}(X).
$$
If the support of $\CE\in\DC(X\times Y)$ has dimension at most $d$, then $\ch_{i}(\CE)=0$ for $i<d$.
The same vanishing holds for $\Mv_{i}(\CE)$, so for every $j$, we have
\begin{equation}\label{preserve-eq}
\Phi_{\CE}^{\CH}\bigl(\CH^{\geq j}(X)\bigr)
\subset\CH^{\geq j}(Y)
\end{equation}
and multiplication by $e^{m}$ preserves this filtration.
\end{rem}

\subsection{Chow motives of surfaces}
Let $Z$ be a smooth projective surface.
We will use the refined Chow--K\"unneth decomposition  \cite[Proposition 14.2.3]{KMP07}:
\begin{equation}\label{CK-decomp}
\mathfrak{h}(Z)=\mathfrak{h}^{0}(Z)\oplus \mathfrak{h}^{1}(Z)
\oplus \mathfrak{h}^{2}_{\alg}(Z)\oplus \mathfrak{h}^{2}_{\tr}(Z) \oplus \mathfrak{h}^{3}(Z) \oplus \mathfrak{h}^{4}(Z).
\end{equation}
Here $\mathfrak{h}^{i}$ denotes the degree-$i$ motive of $Z$, with $\mathfrak{h}^{2}= \mathfrak{h}^{2}_{\alg}(Z)\oplus \mathfrak{h}^{2}_{\tr}(Z)$.
In the summands, $\mathfrak{h}^{0}(Z)\cong \mathbf{1}$,  $\mathfrak{h}^{4}(Z)\cong \mathbf{1}(-2)$, and $\mathfrak{h}^{2}_{\alg}(Z)\cong \mathbf{1}(-1)^{\oplus\rho(Z)}$, where $\rho(Z)$ is the Picard number of $Z$. 
The motives $\mathfrak{h}^{1}(Z)$ and $\mathfrak{h}^{3}(Z)(1)$ are of curve type, i.e. are direct summands of finite sums of degree-$1$ Chow motives of curves.
Following \cite[\S 1.1 , \S 1.2]{FV21},
the {\it Betti realization} of a motive $\mathcal{M}:=(Z,\pi, 0)$ is defined by 
$H^{\ast}(\mathcal{M})=\pi_{\ast}H^{\ast}(Z,\QN)$. 
Note that the Betti realizations $H^{\ast}(\mathfrak{h}^{0}(Z))=H^{0}(Z,\QN)$, $H^{\ast}(\mathfrak{h}^{4}(Z))=H^{4}(Z,\QN)$,
$H^{\ast}(\mathfrak{h}_{{\rm alg}}^{2}(Z))=\NS(Z)_{\QN}$ and $H^{\ast}(\mathfrak{h}_{{\rm tr}}^{2}(Z))=\pi_{\tr,Z}^{2}H^{2}(Z,\QN)$. Here $\NS(Z)_{\QN}$ is the N\'eron--Severi group of $Z$ with rational coefficients.
We denote by $\pi_{Z}^{i}: \mathfrak{h}(Z)\rightarrow \mathfrak{h}^{i}(Z)$, $i=0,1,3,4$, $\pi_{\tr, Z}^{2}:\mathfrak{h}(Z)\rightarrow \mathfrak{h}^{2}_{\tr}(Z)$ and $\pi_{\alg, Z}^{2}:\mathfrak{h}(Z)\rightarrow \mathfrak{h}^{2}_{\alg}(Z)$ the projections.

Now let $\Phi_{\CE}: \DC(X)\xrightarrow{\ \simeq \ } \DC(Y)$ be a Fourier--Mukai equivalence between smooth projective surfaces $X$ and $Y$. 
Then, one has

\begin{lem}\label{motives-lem}
If $\Mv_{2}(\CE)_{\ast}$ induces isomorphisms on $H^{0}$, $H^{1}$, $\NS_{\QN}$, $H^{3}$, and $H^{4}$, then $\Mv_{2}(\CE)_{\ast}:  \mathfrak{h}(X)\rightarrow \mathfrak{h}(Y)$ is an isomorphism.
\end{lem}

\begin{proof}
By \cite[Theorem 1.4(ii)]{FV21}, we have $\Hom(\mathfrak{h}^i(X),\mathfrak{h}^j(Y))=0$ for $i<j$.
Moreover, for $Z=X$ or $Z=Y$, by \cite[\S 1.2.2]{FV21}, we have
$$
\Hom(\mathbf{1}(-1),\mathfrak{h}^{2}_{\tr}(Z))=0=\Hom(\mathfrak{h}^{2}_{\tr}(Z),\mathbf{1}(-1)).
$$
Set $\psi_{i}:=\pi^{i}_{Y}\circ \Mv_{2}(\CE)_{\ast}\circ\pi^{i}_{X}$.
Let $\psi_{\tr}:=\pi^{2}_{\tr,Y}\circ \Mv_{2}(\CE)_{\ast}\circ\pi^{2}_{\tr,X}$ and $\psi_{\alg}:=\pi^{2}_{\alg,Y}\circ \Mv_{2}(\CE)_{\ast}\circ\pi^{2}_{\alg,X}$. 
Hence, with respect to \eqref{CK-decomp}, 
we have
\begin{equation}\label{matrix-morph}
\Mv_{2}(\CE)_{\ast}=
\begin{pmatrix}
\psi_{0}&\star&\star&\star&\star&\star\\
0&\psi_{1}&\star&\star&\star&\star\\
0&0&\psi_{\alg}&0&\star&\star\\
0&0&0&\psi_{\tr}&\star&\star\\
0&0&0&0&\psi_{3}&\star\\
0&0&0&0&0&\psi_{4}
\end{pmatrix}. 
\end{equation}
By \cite[\S 1.2.3]{FV21}, the morphism 
$
\psi_{\tr}: \mathfrak{h}^{2}_{\tr}(X)\xrightarrow{\ \simeq\ } \mathfrak{h}^{2}_{\tr}(Y)
$
is an isomorphism.
Its inverse is $
\pi^{2}_{\tr,X}\circ \Mv_{2}(\CE^{\vee}\otimes q^{\ast}\omega_{X})_{\ast}\circ\pi^{2}_{\tr,Y}
$. 
Since $\Mv_{2}(\CE)$ has codimension two on $X\times Y$, its Betti realization
preserves cohomological degree. 
By hypothesis, the isomorphisms on $H^{0}$ and $H^{4}$ yield that $\psi_{0}$ and $\psi_{4}$ are isomorphic.
Note that $\mathfrak{h}_{\alg}^{2}(Z)\cong \mathbf{1}(-1)^{\oplus \rho(Z)}$ and its Betti realization is identified with $\NS(Z)_{\QN}$.
Hence, the isomorphism between $\NS_{\QN}$ yields that $\psi_{\alg}$ is an isomorphism.

Moreover, 
since $\mathfrak{h}^{1}$ and $\mathfrak{h}^{3}(1)$ are of curve type and the Betti realization is conservative on the category of motives of curve type, by \cite[Proposition 1.5]{FV21}, we obtain that $\psi_{1}$ and $\psi_{3}$ are isomorphic.
As a result, after composing the diagonal morphism ${\rm diag}(\psi_{0}^{-1}, \psi_{1}^{-1},\psi_{\alg}^{-1}, \psi_{\tr}^{-1},\psi_{3}^{-1},\psi_{4}^{-1})$, by \eqref{matrix-morph}, $\Mv_{2}(\CE)_{\ast}$ becomes the identity matrix plus a strictly upper triangular morphism (hence nilpotent).
Hence, $\Mv_{2}(\CE)_{\ast}$ is an isomorphism.
\end{proof}

\subsection{Spherical twists on Calabi--Yau threefolds}

By a Calabi--Yau manifold, we mean a smooth projective variety whose the canonical sheaf is trivial.
Let $X$ be a Calabi--Yau threefold. 
Recall that an object $\SO \in\DC(X)$ is called {\it spherical} if $\RHom(\SO,\SO)\cong \CN\oplus\CN[-3]$.    

\begin{defn}
The {\it spherical twist} $T_{\SO}$ associated to a spherical object $\SO\in \DC(X)$ is defined to be the Fourier--Mukai functor
$$
T_{\SO}=\Phi_{\CP_{\SO}}: \DC(X) \longrightarrow \DC(X),
$$
where the kernel $\CP_{\SO}:=\Cone(\SO^{\vee}\boxtimes \SO \xrightarrow{ \ {\rm ev}\ } \Delta_{\ast}\CO_{X})$ and $\SO^{\vee}:=R\mathcal{H}om(\SO,\CO_{X})$.
\end{defn} 

In fact, the spherical twist $T_{\SO}$ is an autoequivalence (see \cite[Theorem 1.2]{ST01} or \cite[Proposition 8.6]{Huy06}). 
We will use the following basic properties:
\begin{eqnarray}
[T_{\SO}(\mathcal{A})]&= &[\mathcal{A}]-\chi(\SO,\mathcal{A})[\SO]  \;\;\;\;\;\;\;\;\;\;\;\;\;\;\textrm{ in } K_{0}(X), \label{twiST01-eq1}\\
T_{\SO}^{\CH}(x)&= &x-\biggl(\int_{X} \Mv(\SO^{\vee}) x \biggr)\Mv(\SO) \;\;\;\;  \text{ in }\CH^{\ast}(X), \label{twiST01-eq2}
\end{eqnarray}
where $K_{0}(X)$ is the Grothendieck group of $X$, the Mukai vector $\Mv(\CE):=\ch(\CE)\sqrt{\td_{X}}$ and the Euler characteristic $\chi(\SO,\mathcal{A}):=\sum_{i}(-1)^{i}\dim\Ext^{i}_{X}(\SO,\mathcal{A})$.
Here, we use $\int_{X}$ to denote the degree of the zero-cycle component or for evaluation of the top-degree component on $[X]$.

\begin{ex}\label{Ext-eq-ex}
Suppose that $i: C\hookrightarrow X$ is a smooth rational curve with normal bundle $N_{C/X}\cong \CO_{\PB^{1}}(-1)^{\oplus 2}$. 
Then, for every line bundle $L$ on $C$, the direct image $i_{\ast}L\in \DC(X)$ is a spherical object. 
In fact, note that $\mathcal{E}xt^{q}(i_{\ast}L,i_{\ast}L)\cong i_{\ast}(\wedge^{q} N_{C/X})$ for $0 \leq q\leq 2$, and $\mathcal{E}xt^{q}(i_{\ast}L,i_{\ast}L)=0$ for $q>2$.
The local-to-global Ext spectral sequence,
$$
E_{2}^{p,q}=H^{p}(C, \wedge^{q} N_{C/X}) \Longrightarrow \Ext^{p+q}(i_{\ast}L,i_{\ast}L),
$$
has only $1$-dimensional terms, located in bidegrees $(0,0)$ and $(1,2)$. This implies that $i_{\ast}L\in \DC(X)$ is a spherical object.
\end{ex}
 
The following key lemma will be used in the proof of Theorem \ref{mainthm}. 

\begin{lem}\label{obstruction-lem}
Let $X$ be a Calabi--Yau threefold and let $\SO\in\DC(X)$ be a spherical object. Suppose that in $\CH^{\ast}(X)$,
\begin{equation}\label{target-eq}
\ch_{\leq 2}(\SO)=(0,f,\gamma), 
\;\; f^{2}=0,\;\; \int_{X} f\gamma=1.
\end{equation}
Then, $f$ is numerically nonzero and, for every $\ell\in\CH^{1}(X)$,
\begin{equation*}
T_{\SO}^{\CH}(e^{\ell} f)=e^{\ell} f-\Mv(\SO)\in \CH^{\geq 2}(X),
\end{equation*}
where $T_{\SO}^{\CH}:=\Phi_{\CP_{\SO}}^{\CH}$.
\end{lem}

\begin{proof}
Since $\int_{X} f\gamma=1$, so $f$ is numerically nonzero. 
Since $X$ is Calabi--Yau, so $c_{1}(X)=0$ and thus the codimension one component of $\sqrt{\td_{X}}$ vanishes. 
Note that, modulo $\CH^{3}(X)$, the Mukai vectors $\Mv(\SO)\equiv f+\gamma$ and $\Mv(\SO^{\vee})\equiv -f+\gamma$. 
Thus, we have
$$
\int_{X} \Mv(\SO^{\vee})e^{\ell} f=\int_{X}(\gamma f-\ell f^{2})=1.
$$
Combining with \eqref{twiST01-eq2}, we obtain
$$
T_{\SO}^{\CH}(e^{\ell} f)=e^{\ell} f-\Mv(\SO).
$$
Since $\ch_{\leq 1}(e^{\ell}f)=(0,f)=\ch_{\leq 1}(\Mv(\SO))$, we conclude that $T_{\SO}^{\CH}(e^{\ell} f)\in \CH^{\geq 2}(X)$.
\end{proof}


\section{Proof of Theorem \ref{mian-surface}}\label{proof-sec-thm1}

This section is devoted to the proof of Theorem \ref{mian-surface}.
Let us first fix some notation. 
For a smooth projective surface $Z$ and $\alpha \in H^{j}(Z,\QN)$, set
$$
\alpha^{\star}=(-1)^{j(j-1)/2}\alpha,
\;\; Q_{Z}(\alpha,\beta)=\int_{Z} \alpha^{\star}\cup\beta,
$$
and extend these linearly. 
We use the same definition of $\star$ on products.
For an even class $\gamma \in H^{2m}(Z,\QN)$, we have
$$
(\alpha\cup\gamma)^{\star} =  \alpha^{\star}\cup\gamma^{\star}
= (-1)^{m}\alpha^{\star}\cup\gamma.
$$
By graded commutativity of the cup product and Poincar\'e duality, the pair $Q_{Z}$ is a symmetric and non-degenerate bilinear form.
Consider the subspaces
\begin{equation*}
\begin{aligned}
V_{Z} &:= H^{0}(Z,\QN)\oplus\NS(Z)_{\QN}\oplus H^{4}(Z,\QN),\\
E_{Z} &:= H^{1}(Z,\QN), \\
F_{Z} &:= H^{3}(Z,\QN)(1).
\end{aligned}
\end{equation*}
Here the Tate twist makes both $E_{Z}$ and $F_{Z}$ are pure of weight $1$.
Identifying $H^{0}(Z,\QN)$ and $H^{4}(Z,\QN)$ with $\QN$ via the unit and point classes, we obtain that for $(r,D,s),(r^{\prime},D^{\prime},s^{\prime})\in V_{Z}$ and $x,y\in E_{Z}$, $u,v\in F_{Z}$:
\begin{eqnarray}
Q_{Z}\bigl((r,D,s),(r^{\prime},D^{\prime},s^{\prime})\bigr) &=& rs^{\prime}+r^{\prime}s - D\cdot D^{\prime}, \label{pairings-eq1}\\
Q_{Z}(x+u,\,y+v) &= &\int_{Z} (x\cup v + y\cup u). \label{pairings-eq2}
\end{eqnarray}
We set $e_{Z} = (1,0,0)$ and $\eta_{Z} = (0,0,1)$ in $V_{Z}$.
On the subspace $V_{Z}$, we denote by $\langle u,v\rangle=-Q_{Z}(u,v)$ the Mukai pairing.

Let $H$ be an ample divisor on $Z$. 
By the hard Lefschetz theorem, the map $N: E_{Z} \rightarrow F_{Z}$, $x\mapsto \mathrm{cl}(H)\cup x$ is an isomorphism, where $\mathrm{cl}(H)$ is the cohomology class of $H$. For $t\in \QN$, we denote by
$$
\Gr(tN) = \{x + tNx \mid x \in E_{Z}\} \subset E_{Z}\oplus F_{Z}
$$
the graph of $tN$. 
By a direct computation, $\Gr(tN)$ is isotropic with respect to $Q_{Z}$, i.e. $Q_{Z}(u,v)=0$ for all $u,v\in\Gr(tN)$.

\begin{lem}\label{odd-lem}
Let $\Lambda \subset E_{Z} \oplus F_{Z}$ be a rational Hodge substructure of dimension $\dim E_{Z}$. 
If $\Lambda$ is isotropic with respect to $Q_{Z}$,
then $\Gr(tN) \cap \Lambda = 0$ for all but finitely many $t \in \QN$.
\end{lem}

\begin{proof}
Denote by $\pr_{E_{Z}}: E_{Z}\oplus F_{Z}\to E_{Z}$ the projection and consider its restriction $\pr_{E_{Z}}|_{\Lambda}: \Lambda \to E_{Z}$.
Let $U:= \im(\pr_{E_{Z}}|_{\Lambda}) \subset E_{Z}$ 
and $K:=\ker(\pr_{E_{Z}}|_{\Lambda})= \Lambda \cap F_{Z}$.
By \eqref{pairings-eq2}, the pairing
$$
Q_{Z}(-,-): E_{Z}\times F_{Z}\rightarrow \QN,\; (x,v) \mapsto \int_{Z} x\cup v
$$
is non-degenerate. 
Since $\Lambda$ is $Q_{Z}$-isotropic, so $K$ annihilates $U$ under the pair $Q_{Z}$.
Let $U^{\ast}:=\Hom(U,\QN)$ be the dual space.
We define a linear map $\varphi:F_{Z}\rightarrow U^{\ast}, y\mapsto (x\mapsto Q_{Z}(x,y))$. Since $Q_{Z}$ is non-degenerate, so $\varphi$ is surjective. Set $U^{\perp}:=\ker(\varphi)$. 
Then, $K\subset U^{\perp}$ and 
$$
\dim U^{\perp}=\dim F_{Z}-\dim U = \dim E_{Z}-\dim U =\dim\Lambda-\dim U=\dim K.
$$
This implies that $K=U^{\perp}$.
Hence, $\varphi$ induces an isomorphism $\overline{\varphi}:F_{Z}/K\xrightarrow{\simeq}U^{\ast}$ and $\overline{\varphi}\circ\pi=\varphi$, where $\pi:F_{Z}\rightarrow F_{Z}/K$ is a natural morphism.
Consider the natural morphism
\begin{align*}
\mathrm{id}_{U} \oplus \pi: U\oplus F_{Z}& \rightarrow U\oplus F_{Z}/K\\
(x,y) & \mapsto (x,\overline{y}).
\end{align*}
For every $x\in U$, choose a $y\in F_{Z}$ such that $(x,y)\in \Lambda$.
Since $K=\Lambda\cap F_{Z}$,  $\overline{y}:=\pi(y)$ is independent of the choice of $y$.
Thus, there is a well-defined linear map $\beta:U \rightarrow F_{Z}/K$, $x\mapsto \overline{y}$.
Hence, we derive 
\begin{equation}\label{graph-of-beta-equ-Lambda}
\big(\mathrm{id}_{U}\oplus\pi \big) (\Lambda)=\{(x,\beta(x))\mid x\in U\}=\Gamma_{\beta},
\end{equation}
where $\Gamma_{\beta}$ is the graph of $\beta$.

Next, we shall show that $\pi\circ (N|_{U}): U \rightarrow F_{Z}/K$ is an isomorphism.
In fact, the composition
$\xymatrix@C=0.5cm{
U \ar[r]^{N\;\;} & F_{Z} \ar[r]^{\pi\;\;\;\;} & F_{Z}/K \ar[r]^{\;\;\overline{\varphi}} & U^{\ast}
}$
gives a bilinear form on $U$ as follows:
\begin{align*}
b(x_{1},x_{2}) & = (\overline{\varphi}\circ\pi\circ (N|_{U}))(x_{2})(x_{1})= (\varphi\circ N|_{U})(x_{2})(x_{1}) \\
&= Q_{Z}\bigl(x_{1},N|_{U}(x_{2})\bigr) = \int_{Z} x_{1} \cup \mathrm{cl}(H) \cup x_{2}.
\end{align*}
The ample divisor $H$ induces a polarization $(x,y) \mapsto \int_{Z} x \cup \mathrm{cl}(H) \cup y$ on $H^{1}(Z,\QN)$.
The restriction of this polarization to $U$ is $b$.
Since $U$ is a rational Hodge substructure of $H^{1}(Z,\QN)$, this restriction is non-degenerate. 
Hence, the composition $\overline{\varphi}\circ\pi\circ (N|_{U})$ is an isomorphism and so is $\pi\circ (N|_{U})$.

If $U = 0$, then $\Lambda = F_{Z}$ and thus $\Gr(tN) \cap \Lambda = 0$ for every $t \in \QN$. 
Next, we assume $U \neq 0$. 
By \eqref{graph-of-beta-equ-Lambda}, we have $x + tNx \in \Lambda$ if and only if $\pi(tNx) = \beta(x)$ in $F_{Z}/K$ for $x \in U$. 
We fix bases of $U$ and $F_{Z}/K$.
Let $A_{0}$ and $A_{1}$ be the rational matrices of $\beta$ and $\pi\circ (N|_{U})$, respectively, with respect to these bases.
Hence, this condition $\pi(tNx) = \beta(x)$ implies that $(tA_{1} - A_{0})x = 0$, $x\in U$.
Since $\pi\circ (N|_{U})$ is an isomorphism, so $A_{1}$ is non-degenerate.
Note that $\det(tA_{1} - A_{0})$ is a polynomial in $t$ of degree $\dim U$ with nonzero leading coefficient $\det(A_{1})$.
Hence, there are at most $\dim U$ values of $t \in \QN$ such that $\det(tA_{1}-A_{0})=0$. 
Therefore, we conclude that $\Gr(tN) \cap \Lambda = 0$ for all but finitely many $t\in \QN$.
\end{proof}

Next, let $\Phi_{\CP}: \DC(X)\rightarrow \DC(Y)$ be a Fourier--Mukai equivalence between smooth projective surfaces, and write $\Phi^{H}:=\Phi_{\CP}^{H}$.
Let $\ell\in\NS(X)_{\QN}$ and $m\in\NS(Y)_{\QN}$.

\begin{lem}\label{pair-lem}
The map $e^{m}\Phi^{H}e^{\ell}$ induces isometries $V_{X}\rightarrow V_{Y}$ and $E_{X}\oplus F_{X}\rightarrow E_{Y}\oplus F_{Y}$.
Moreover, the latter is an isomorphism of rational Hodge structures.
\end{lem}

\begin{proof}
Note that an algebraic correspondence of codimension $i$ shifts Hodge bidegrees by $(i-2,i-2)$.
Hence, both $\Phi^{H}$ and its inverse preserve the parity of cohomological degrees.
By Lefschetz $(1,1)$-theorem, $\Phi^{H}$ restricts to an isomorphism of rational vector spaces
$
\Phi^{H}|_{V_{X}}: V_{X}\xrightarrow{\ \simeq\ } V_{Y}.
$
Moreover, taking into account the Tate twists in the definitions of $F_{X}$ and $F_{Y}$, it follows that $\Phi^{H}$ induces an isomorphism of rational Hodge structures
$
E_{X}\oplus F_{X}\xrightarrow{\ \simeq\ } E_{Y}\oplus F_{Y}.
$
The same statements hold for multiplication by $e^{\ell}$ and $e^{m}$ on the respective cohomology groups.
Since $(e^{\ell}\alpha)^{\star}=e^{-\ell}\alpha^{\star}$, multiplication by $e^{\ell}$ preserves $Q_{X}$.
Similarly, multiplication by $e^{m}$ preserves $Q_{Y}$.
Therefore, it is sufficient to prove that $\Phi^{H}$ is an isometry.

Set $a=q^{\ast}c_{1}(\omega_{X})$ and $b=p^{\ast}c_{1}(\omega_{Y})$. 
By \cite[Proposition 5.9]{Huy06}, the right and left adjoint kernels of $\Phi_{\CP}$ are $\CP^{\vee}\otimes q^{\ast}\omega_X[2]$ and $\CP^{\vee}\otimes p^{\ast}\omega_Y[2]$.
Both adjoint kernels represent the inverse equivalence.
Since the Fourier--Mukai kernel is unique up to isomorphism, we have $\CP^{\vee}\otimes q^{\ast}\omega_X[2]\cong \CP^{\vee}\otimes p^{\ast}\omega_Y[2]$ and thus $(e^{a}-e^{b})\Mv(\CP^{\vee})=0$.
Set $e^{a}-e^{b}=(a-b)u$.
Note that the constant term of $u$ is $1$. 
Hence, $u-1$ is nilpotent and thus $u$ is invertible. 
It follows that $(a-b)\Mv(\CP^{\vee})=0$.
Using $\ch(\CP)^{\star}=\ch(\CP^{\vee})$ and $\td_Z^\star=e^{c_1(\omega_Z)}\td_Z$, we get 
\begin{equation}\label{vCP-star}
\Mv(\CP)^{\star}=e^{(a+b)/2}\Mv(\CP^{\vee})=e^{a} \Mv(\CP^{\vee}).
\end{equation}
Note that  $(\Phi_{\CP})^{-1}=\Phi_{\CP^{\vee}\otimes q^{\ast}\omega_{X}[2]}$.
According to \eqref{vCP-star}, we obtain $(\Phi_{\CP}^{H})^{-1}$ is represented by $\Mv(\CP)^{\star}$.
Since $p_{\ast}$ and $q_{\ast}$ decrease the cohomological degree by $4$, they commute with the involution $\star$.
By projection formula, we have
$$
Q_{Y}(\Phi^{H}(\alpha),\beta)
=\int_{X\times Y}q^{\ast}(\alpha^{\star})\cup \mathrm{cl}(\Mv(\CP)^{\star})\cup p^{\ast}\beta
 =Q_{X}(\alpha,(\Phi^{H})^{-1}(\beta)).
$$
This completes the proof.
\end{proof}

Moreover, we have:  

\begin{lem}\label{even-lem}
There exist $\ell_{0}\in\NS(X)_{\QN}$ and $m_{0}\in\NS(Y)_{\QN}$ such that the three diagonal blocks of $\Phi^{H}_{0}:=e^{m_{0}} \Phi^{H} e^{\ell_{0}}$ on $V_{X}\rightarrow V_{Y}$ are isomorphisms.
\end{lem}

\begin{proof}
Fix a basis $D_{1},\dots,D_{\rho}$ of $\NS(X)_{\QN}$ and an ample class $A$ on $X$, where $\rho$ is the Picard number of $X$.
For each $i$, 
the vectors $e^{t D_{i}}e_{X}=(1,t D_{i},\frac{1}{2}t^{2} D_{i}^{2})$. 
As $t$ varies, these vectors span the subspace generated by $e_{X}$, $D_{i}$ and $D_{i}^{2}\eta_{X}$. 
Since $A$ is ample, we have $A^{2}>0$ and thus $e^{A} e_{X}$ has non-zero $H^{4}$-component $\frac{1}{2}A^{2}\eta_{X}$.
Hence, the vectors $e^{D} e_{X}$ for $D\in\NS(X)_{\QN}$ span $V_{X}$.

By Lemma \ref{pair-lem}, the restriction
$ \Phi^{H}|_{V_{X}}:
V_{X}\xrightarrow{\simeq}V_{Y}$
is an isomorphism.
Since the vectors $e^{D}e_{X}$, with $D\in\NS(X)_{\QN}$, span $V_{X}$, thus at least one of these images has a nonzero $H^{0}$-component.
Hence, we may choose $\ell_{0}\in\NS(X)_{\QN}$ such that
$$
\Phi^{H}(e^{\ell_{0}}e_{X})=(r,D,s) \text{ with } r\neq 0.
$$
Since $e_{X}$ is isotropic and $\Phi^{H}e^{\ell_{0}}$ preserves the Mukai pairing, it follows from \eqref{pairings-eq1} that
$$
0=\langle (r,D,s),(r,D,s)\rangle=D^{2}-2rs.
$$
Thus, we have $D^{2}=2rs$. 
Set $m_{0}=-D/r\in\NS(Y)_{\QN}$.
Then, we get
$$
\Phi^{H}_{0}(e_{X})
=e^{-D/r}(r,D,s)
=(r,0,s-D^{2}/(2r))
=r e_{Y}.
$$
Let $\Phi^{H}_{0}(\eta_{X}):=(a_{\eta},D_{\eta},c_{\eta})$.
Since $\langle e_{X},\eta_{X}\rangle=-1$ and $\Phi^{H}_{0}$ preserves the Mukai pairing, we derive 
$$-1=\langle e_{X},\eta_{X}\rangle=\langle \Phi^{H}_{0}(e_{X}),\Phi^{H}_{0}(\eta_{X})\rangle=\langle r e_{Y},(a_{\eta},D_{\eta},c_{\eta})\rangle=-r c_{\eta}.$$
Hence, we deduce that $c_{\eta}=r^{-1}$ and the $H^{4}$-component of $\Phi^{H}_{0}(\eta_{X})$ is $r^{-1}\eta_{Y}$.

Likewise, for any $B\in\NS(X)_{\QN}$, write $\Phi^{H}_{0}(B)=(a_{B},B^{\prime},c_{B})$, where $a_{B}$, $c_{B}\in \mathbb{Q}$ and $B^{\prime}\in \NS(Y)_{\QN}$.
Since $\Phi^{H}_{0}$ preserves the Mukai pairing, we obtain
$$
0=\langle e_{X},B\rangle=\langle \Phi^{H}_{0}(e_{X}),\Phi^{H}_{0}(B)\rangle
=\langle r e_{Y},(a_{B},B^{\prime},c_{B})\rangle=-r c_{B}.
$$
As $r\neq 0$, so $c_{B}=0$ and $\Phi^{H}_{0}(B)=(a_{B},B^{\prime},0)$.
By \eqref{pairings-eq1} and Lemma \ref{pair-lem}, for any $B_{1},B_{2}\in\NS(X)_{\QN}$, we have
\begin{equation}\label{intersect-form}
B_{1}\cdot B_{2} = \langle B_{1},B_{2}\rangle
=\langle \Phi^{H}_{0}(B_{1}),\Phi^{H}_{0}(B_{2}) \rangle
= B_{1}^{\prime}\cdot B_{2}^{\prime}.
\end{equation}
Define $g:=\pi_{Y2}\circ \Phi^{H}_{0}|_{\NS(X)_{\QN}}:\NS(X)_{\QN} \rightarrow \NS(Y)_{\QN}$, $B\mapsto B^{\prime}$, where $\pi_{Y2}$ denotes the natural projection onto $\NS(Y)_{\QN}$.
Then, by \eqref{intersect-form}, we know $g$ preserves the intersection form, i.e., $B_{1}\cdot B_{2} = g(B_{1})\cdot g(B_{2})$ for $B_{1}$, $B_{2}\in \NS(X)_{\QN}$.
By Hodge index Theorem, this intersection form on $\NS(X)_{\QN}$ is non-degenerate.
If $B\in \ker(g)$, then for any $B_{1}\in \NS(X)_{\QN}$, we obtain $B\cdot B_{1}=g(B)\cdot g(B_{1})=0\cdot g(B_{1})=0$.
By the nondegeneracy of the intersection form, we derive $B=0$.
It follows that $g$ is injective.
By Lemma \ref{pair-lem}, we have $\dim V_{X}=\dim V_{Y}$.
This gives $\dim\NS(X)_{\QN}=\dim\NS(Y)_{\QN}$ and thus $g$ is an isomorphism.
Therefore, all three diagonal blocks of $\Phi^{H}_{0}$ on $V_{X}\rightarrow V_{Y}$ are isomorphisms.
\end{proof}

Now we are ready to finish the proof of Theorem \ref{mian-surface}.

\begin{proof}[Proof of Theorem \ref{mian-surface}]
Choose $\ell_{0}, m_{0}$, and $\Phi^{H}_{0}$ as in Lemma \ref{even-lem}. 
Fix ample divisors $H_{X}$ on $X$ and $H_{Y}$ on $Y$. 
For simplify, we also use same notation to stand for the cohomology class of $H_{X}$ and $H_{Y}$, respectively.
Let $N_{X}$ and $N_{Y}$ be the maps given by cup product with $H_{X}$ and $H_{Y}$, respectively.
For $t\in\QN$, consider
$$
 \Phi^{H}_{t}:= e^{t H_{Y}} \Phi^{H}_{0} e^{t H_{X}}.
$$ 
Each of the three diagonal blocks from $V_{X}$ to $V_{Y}$ is given by a matrix whose entries are polynomials in $t$.
By Lemma \ref{even-lem}, three blocks are isomorphic at $t=0$.
Thus, their determinant are nonzero polynomials in $t$ and hence nonvanishing for all but finitely many $t\in\QN$.

Now we consider the two diagonal blocks on the odd cohomology summands.
By Lemma \ref{pair-lem} and Poincar\'e duality, we have $\dim E_{X}=\dim F_{X}=\dim E_{Y}=\dim F_{Y}$.
Let $\pi_{E_{Y}}: E_{Y}\oplus F_{Y} \rightarrow E_{Y}$ and $\pi_{F_{Y}}: E_{Y}\oplus F_{Y} \rightarrow F_{Y}$ be the natural projections.
The two diagonal blocks of $\Phi^{H}_{t}$ are given by $A_{1t}:=\pi_{E_{Y}}\circ \Phi^{H}_{t}|_{E_{X}}$ and $A_{3t}:=\pi_{F_{Y}}\circ \Phi^{H}_{t}|_{F_{X}}$.
Note that $e^{tH_{Z}}(x,y)=(x,y+tN_{Z}x)$, where $x\in E_{Z}$, $y\in F_{Z}$ and $Z\in \{X,Y\}$.
In particular, we know 
\begin{equation}\label{etHZ-special-cases}
e^{tH_{Z}}(x,0)=(x,tN_{Z}x) \textrm{ and }e^{tH_{Z}}(0,y)=(0,y).
\end{equation}
For $x\in E_{X}$, we have 
\begin{equation}\label{A1t-decomposition-eq}
A_{1t}(x)=\pi_{E_{Y}}\circ \Phi^{H}_{t}(x)=\pi_{E_{Y}}( e^{tH_{Y}}\Phi^{H}_{0}e^{tH_{X}}(x))=\pi_{E_{Y}}(\Phi^{H}_{0}e^{tH_{X}}(x)).
\end{equation}
Suppose $u\in \ker A_{1t}$.
Then, by \eqref{A1t-decomposition-eq}, we derive $\pi_{E_{Y}}(\Phi^{H}_{0}e^{tH_{X}}(u))=0$.
This gives $\Phi^{H}_{0}e^{tH_{X}}(u)\in F_{Y}$ and thus $e^{tH_{X}}(u)\in (\Phi^{H}_{0})^{-1}(F_{Y})$.
In addition, we have $e^{tH_{X}}(u)\in \Gr(tN_{X})$.
Hence, by \eqref{etHZ-special-cases}, we deduce 
\begin{equation}\label{ker-A1t-eq}
e^{tH_{X}}(\ker(A_{1t}))=\Gr(tN_{X})\cap (\Phi^{H}_{0})^{-1}(F_{Y}).
\end{equation}
Similarly, using $e^{-tH_{Y}}(E_{Y})=\Gr(-tN_{Y})$, we have
\begin{equation}\label{ker-A3t-eq}
\Phi^{H}_{0}(\ker A_{3t})=\Gr(-tN_{Y})\cap \Phi^{H}_{0}(F_{X}).
\end{equation}
Since the multiplication by $e^{tH_{X}}$ and the map $\Phi^{H}_{0}$ are isomorphisms, the two diagonal blocks are injective by equations \eqref{ker-A1t-eq}, \eqref{ker-A3t-eq} and thus are isomorphisms, precisely when
\begin{equation}\label{two-graphs-eq}
\Gr(tN_{X})\cap (\Phi^{H}_{0})^{-1}(F_{Y})=0 \textrm{ and }\Gr(-tN_{Y})\cap \Phi^{H}_{0}(F_{X})=0.
\end{equation}
By Lemma \ref{pair-lem}, since $F_{X}$ and $F_{Y}$ are isotropic Hodge structures, both $(\Phi^{H}_{0})^{-1}(F_{Y})\subset E_{X}\oplus F_{X}$ and $\Phi^{H}_{0}(F_{X})\subset E_{Y}\oplus F_{Y}$ are isotropic Hodge substructures of dimension equal to $\dim E_{X}$ and $\dim E_{Y}$, respectively.
Applying Lemma \ref{odd-lem} shows that both intersections in \eqref{two-graphs-eq} vanish for all but finitely many $t\in\QN$. 
Since the determinants of all five blocks are polynomials in $t$ that are not identically zero, their product is a nonzero polynomial in $t$, so we may pick an integer $t\in\ZN$ for which all five blocks are invertible.

Set $\ell=\ell_{0}+tH_{X}$ and $m=m_{0}+tH_{Y}$, so that
$e^{m} \Phi^{H} e^{\ell} = \Phi^{H}_{t}$. To pass to line bundles, regard the five determinants of the corresponding blocks of $e^{km} \Phi^{H} e^{k\ell}$ as polynomials in a parameter $k$. 
At $k=1$ these blocks are invertible, so each polynomial is nonzero. 

Thus, we can choose a positive integer $k$ such that $k\ell$ and $km$ are integral divisor classes and the five blocks of $e^{km} \Phi^{H} e^{k\ell}$ are invertible.
Set $k\ell$ and $km$ are respented by line bundles $L$ on $X$ and $M$ on $Y$.
By the cohomological version of \eqref{middle-eq}, the map $\Mv_{L,M}(\CP)_{\ast}$ induces isomorphisms on $H^{0}$, $H^{1}$, $\NS_{\QN}$, $H^{3}$ and $H^{4}$.
Applying the Lemma \ref{motives-lem} to Fourier--Mukai kernel $q^{\ast}L\otimes\CP\otimes p^{\ast}M$, we deduce that $\Mv_{L,M}(\CP)_{\ast}:\mathfrak{h}(X)\xrightarrow{ \simeq }\mathfrak{h}(Y)$ is an isomorphism.
\end{proof}


\section{An Atiyah flop between Calabi--Yau threefolds}\label{Atiyah-flop-section}

To prove Theorem \ref{mainthm}, this section constructs an Atiyah flop $X\dashrightarrow Y$ between two non-isomorphic smooth projective Calabi--Yau threefolds.
In the next section, using the flopping curve of $X$, together with a section of the fibration $X\rightarrow \PB^{1}$, we will construct a spherical object on $\DC(X)$ satisfying \eqref{target-eq}. 
This spherical object plays an important role in the proof of Theorem \ref{mainthm}.

\subsection{Construction of the Atiyah flop}

Consider the  hypersurface
$$
W_{0}:=\{u_{1}v_{2} = u_{2}v_{1}\} \subset \PB_{u}^{2} \times \PB_{v}^{2}
$$
which has a single ordinary double point at $o = ([1:0:0], [1:0:0])$. 
We first recall two small resolutions of $W_{0}$:
\begin{enumerate}
\item[(1)] Let $B$ be the blow-up of $\PB^{3}$ at two points $p_{0}=[1:0:0:0]$ and $q=[0:1:0:0]$. 
We denote by $H$ the pullback of the hyperplane class in $\PB^{3}$ and $E_{0}, E_{1}$ for the exceptional divisors over $p_{0}$ and $q$, respectively. 
By projecting from $p_{0}$ and $q$, it yields a rational map
\begin{align*}
\PB^{3} &\dashrightarrow \PB^{2}_{u} \times \PB^{2}_{v}, \\
[x_{0}:x_{1}:x_{2}:x_{3}] &\longmapsto \bigl([x_{1}:x_{2}:x_{3}], [x_{0}:x_{2}:x_{3}]\bigr),
\end{align*}
whose base locus is $\{p_{0}, q\}$ and image is in $W_{0}$. 
Thanks to $|H - E_{0}|$ and $|H - E_{1}|$ are base-point-free on $B$, resolving this rational map, it yields a projective birational morphism
$$
\rho:B \rightarrow W_{0}.
$$
It restricts to $W_{0} \setminus \{o\}$ becoming an isomorphism, and $\rho^{-1}(o)$ is the strict transform $C$ of the line pass through $p_{0}$ and $q$.
Note that $C\cong \PB^{1}$.

\item[(2)] A second small resolution is defined to be  the incidence variety
\begin{equation}\label{dir-eq}
B^{+} = \{tu_{1} = su_{2},\, tv_{1} = sv_{2}\} \subset W_{0} \times \PB^{1}_{[s:t]}.
\end{equation}
Over the factor $\PB^{1}_{[s:t]}$, the defining equations cut out a fiber product of two $\PB^{1}$-bundles.
Thus, $B^{+}$ is smooth and projective. 
The projection to the factor $W_{0}$ gives a projective birational morphism
$$
\rho^{+}: B^{+} \rightarrow W_{0}
$$
which is an isomorphism over  $W_{0}\setminus \{o\}$ and has fiber
$
C^{+}= \{o\} \times \PB^{1}_{[s:t]} \cong  \PB^{1}
$
over the node $o$.
\end{enumerate}
Moreover, by the local structure of an ordinary double point, the above two resolutions are crepant and thenormal bundles of their exceptional curves are 
$$
N_{C/B} \cong  N_{C^{+}/B^{+}} \cong  \CO_{\PB^{1}}(-1)^{\oplus 2}.
$$

Next, we determine the anti-canonical bundles of $B$ and $B^{+}$. 
By construction, we have $\rho^{\ast}\CO_{W_{0}}(1,1) \cong  \CO_{B}(2H - E_{0} - E_{1})$. 
Since the canonical divisor $K_{B} =-4H+2E_{0}+2E_{1}$, this implies that
\begin{equation}\label{minusKB-eq}
-K_{B}\cong \rho^{\ast}\CO_{W_{0}}(2,2).
\end{equation}
Likewise, since $\rho^{+}$ is also a crepant small resolution, we obtain $-K_{B^{+}} \cong (\rho^{+})^{\ast}\CO_{W_{0}}(2,2)$.
Now, we set
$$
W:=\PB^{1} \times W_{0}, \;\; P:=\PB^{1} \times B, \;\; P^{+}:=\PB^{1} \times B^{+},
$$
and let $\pi =\mathrm{id}_{\PB^{1}} \times \rho : P \rightarrow W$ and $\pi^{+} = \mathrm{id}_{\PB^{1}} \times \rho^{+} : P^{+} \rightarrow W$ denote the induced birational morphisms. 
Set $\mathcal{L}:= \CO_{\PB^{1}}(2) \boxtimes \CO_{W_{0}}(2,2)$. 
Choose a general divisor $T \in |\mathcal{L}|$, define $X=\pi^{-1}(T) \subset P$ and $Y = (\pi^{+})^{-1}(T) \subset P^{+}$. 
Then, by \eqref{minusKB-eq}, we have $-K_{P} \cong  \pi^{\ast}\mathcal{L}$ and $-K_{P^{+}} \cong  (\pi^{+})^{\ast}\mathcal{L}$.
Thus, $X$ and $Y$ are anti-canonical divisors.

Note that the morphisms $\pi$ and $\pi^{+}$ are isomorphisms away from the surfaces $E = \PB^{1} \times C \subset P$ and $E^{+} = \PB^{1} \times C^{+} \subset P^{+}$, which they contract onto the singular locus $\Sigma=\PB^{1} \times \{o\}$ of $W$. Since $\CO_{W_{0}}(2,2)$ is globally generated and $\CO_{W_{0}}(2,2)|_{\{o\}} \cong \CN$, by restricting to $\Sigma$, it yields a surjection
$$
H^{0}(W, \mathcal{L}) \longrightarrow H^{0}(\Sigma, \mathcal{L}|_{\Sigma}),
$$
where $H^{0}(\Sigma, \mathcal{L}|_{\Sigma}) \cong  H^{0}(\PB^{1}, \CO_{\PB^{1}}(2))$.
For a general choice of $T \in |\mathcal{L}|$, the scheme-theoretic intersection $T \cap \Sigma = \{q_{1}, q_{2}\}$ thus consists of two distinct reduced points $q_{1} \neq q_{2}$.
We identify $\Sigma$ with $\PB^{1}$ via the first projection and also write $q_{i}$ for the corresponding points of $\PB^{1}$.

By Bertini's theorem, $T$ is smooth away from $\Sigma$, so $X$ and $Y$ are smooth outside $E$ and $E^{+}$, respectively. 
Along $E$ and $E^{+}$, the defining sections of $X$ and $Y$ are the pullback of restriction section of $T$ to $\Sigma$, thus we have
$$
X \cap E = C_{1} \sqcup C_{2},\;\; C_{i} = \{q_{i}\} \times C,
$$
$$
Y \cap E^{+} = C_{1}^{+} \sqcup C_{2}^{+}, \;\; C_{i}^{+}= \{q_{i}\} \times C^{+}.
$$
Since $q_{1}$ and $q_{2}$ are simple zeros of the restricted section, $X$ meets $E$ transversely along $C_{1} \sqcup C_{2}$, and simlarly $Y$ meets $E^{+}$ transversely along $C_{1}^{+} \sqcup C_{2}^{+}$. 
Thus, $X$ and $Y$ are smooth.
Moreover, the normal bundles $N_{C_{i}/X} \cong N_{C_{i}^{+}/Y} \cong \CO_{\PB^{1}}(-1)^{\oplus 2}$. 
In fact, by the product structures on $P$ and $P^{+}$, we have
$N_{C_{i}/P} \cong  \CO_{C_{i}} \oplus \CO_{C_{i}}(-1)^{\oplus 2}$ and $N_{C_{i}^{+}/P^{+}} \cong  \CO_{C_{i}^{+}} \oplus \CO_{C_{i}^{+}}(-1)^{\oplus 2}$.
In the short exact sequence
$$
\xymatrix@C=0.5cm{
0 \ar[r] &  N_{C_{i}/X} \ar[r] & N_{C_{i}/P} \ar[r] & N_{X/P}|_{C_{i}} \ar[r] & 0,
}
$$
the last term is $(\pi^\ast\mathcal L)|_{C_{i}}\cong\CO_{C_{i}}$ since $\pi$ contracts $C_{i}$. 
The last map restricts to an isomorphism on the summand $\CO_{C_{i}}$ coming from the $\PB^{1}$-direction, since $q_{i}$ is a simple zero of the restricted section. Hence projection onto the other summand identifies $N_{C_{i}/X}$ with $\CO_{C_{i}}(-1)^{\oplus 2}$. 
The same argument holds for $C_{i}^{+} \subset Y$.
Away from $C_{1} \sqcup C_{2}$ and $C_{1}^{+} \sqcup C_{2}^{+}$, the birational maps $\pi|_{X} : X \rightarrow T$ and $\pi^{+}|_{Y} : Y \rightarrow T$ are isomorphisms, while $\pi|_{X}$ contracts $C_{1}$ and $C_{2}$ to $q_{1}$ and $q_{2}$ and $\pi^{+}|_{Y}$ contracts $C_{1}^{+}$ and $C_{2}^{+}$ to the same two points. 
Thus, the birational map
\begin{equation}\label{atiyahflop-eq}
\varphi : X \dashrightarrow Y, \;\; \varphi = (\pi^{+}|_{Y})^{-1} \circ (\pi|_{X})    
\end{equation}
is an Atiyah flop along $C_{1} \sqcup C_{2}$.

Finally, by adjunction formulae on $P$ and $P^{+}$, we have
$$
\omega_{X} \cong \CO_{P}(K_{P} + X)|_{X} \cong \CO_{X} \; \textrm{ and }\; \omega_{Y} \cong \CO_{P^{+}}(K_{P^{+}} + Y)|_{Y} \cong \CO_{Y}.
$$
Hence, $X$ and $Y$ are Calabi--Yau.
Moreover, for $(Q,Z)=(P,X)$ or $(P^{+},Y)$, since $Q$ is smooth, projective and rational, we have $H^{j}(Q,\CO_{Q})=0$ for $j>0$. 
By Serre duality and the short exact sequence
$$
\xymatrix@C=0.5cm{
0 \ar[r] & \omega_{Q} \ar[r] & \CO_{Q} \ar[r] & \CO_{Z} \ar[r] & 0,
}
$$
we obtain $H^{0}(Z,\CO_{Z})\cong H^{3}(Z,\CO_{Z})\cong\CN$ and $H^{1}(Z,\CO_{Z})=H^{2}(Z,\CO_{Z})=0$.

\begin{rem}
In the standard CICY list, $Y$ is manifold number $7860$, specified by the configuration matrix
\begin{equation}\label{cicy-eq}
\begin{array}{c|ccc}
\PB^{1}_{[s:t]} & 1 & 1 & 0 \\
\PB^{1}         & 0 & 0 & 2 \\
\PB^{2}_{u}     & 1 & 0 & 2 \\
\PB^{2}_{v}     & 0 & 1 & 2
\end{array}.
\end{equation}
Here, the first two columns encode the incidence equations in \eqref{dir-eq}, while the defining section of $T$ lifts to $\PB^{1} \times \PB^{2}_{u} \times \PB^{2}_{v}$ via the restriction sequence for $W_{0} \subset \PB^{2}_{u} \times \PB^{2}_{v}$ and the vanishing $H^{1}(\PB^{2}_{u} \times \PB^{2}_{v}, \CO(1,1)) = 0$.
This CICY and the two rational curves along its first $\PB^{1}$-factor were previously studied by Buchbinder--Lukas--Ovrut--Ruehle \cite[\S3.2, equations (3.17) and (3.20)]{BLOR20} in the context of heterotic world-sheet instantons. 
More broadly, \eqref{cicy-eq} realizes a Type $1(\mathrm{b})$ flop in the classification of Brodie--Constantin--Lukas--Ruehle \cite[\S\S1, 3--4]{BCLR23}. 
While their work develops the general determinantal contraction and constructs the flopped geometry, the presentation above provides particularly transparent global projective models for both resolutions: a two-point blow-up of $\PB^{3}$ on one side, and the incidence variety \eqref{dir-eq} on the other.
\end{rem}

\subsection{Non-isomorphism of the two Calabi--Yau threefolds}

To establish that $X$ and $Y$ are not isomorphic, we distinguish their numerical intersection forms using an intrinsic invariant. 
For any smooth projective threefold $Z$, consider the cone of square-zero classes
$$
\mathscr{Z}(Z):=\{D \in \NS(Z)_{\QN} 
\mid D^{2} \equiv 0 \text{ in } N^{2}(Z)_{\QN}\}.
$$

We will compare the dimensions of the linear spans $\langle \mathscr{Z}(X) \rangle$ and $\langle \mathscr{Z}(Y) \rangle$.

\begin{lem}\label{distinct-lem}
$\dim_{\QN} \langle \mathscr{Z}(X) \rangle = 1$ and $\dim_{\QN} \langle \mathscr{Z}(Y) \rangle \geq 2$. 
In particular, $X$ and $Y$ are not isomorphic.
\end{lem}

\begin{proof}
We first compute $\NS(X)_{\QN}$ via restriction from $P$. Set
$$
W^{\circ}=W \setminus \Sigma, \;\; T^{\circ} =T \setminus \{q_{1}, q_{2}\},
$$
and set $P^{\circ}= \pi^{-1}(W^{\circ})$ and $X^{\circ}=X \cap P^{\circ}$. 
Since $\pi|_{P^{\circ}}: P^{\circ} \rightarrow W^{\circ}$ and $\pi|_{X^{\circ}}: X^{\circ} \rightarrow T^{\circ}$ are isomorphisms and the complements of $P^{\circ}, W^{\circ}, X^{\circ}, T^{\circ}$ have codimension at least two in normal ambient varieties, the Weil divisor class groups satisfy
$$
\Cl(P) \cong  \Cl(P^{\circ}) \cong  \Cl(W^{\circ}) \cong  \Cl(W), \;\;
\Cl(X) \cong  \Cl(X^{\circ}) \cong  \Cl(T^{\circ}) \cong  \Cl(T),
$$
compatibly with restriction. 
Here, $W$ is normal and projective of dimension four (being a complete intersection in $\PB^{1} \times \PB^{2} \times \PB^{2}$ smooth in codimension one), and $T \subset W$ is a normal Cartier divisor (smooth away from the two isolated ordinary double points $q_{1}, q_{2}$). 
By the Grothendieck--Lefschetz theorem for divisor class groups \cite[Theorem 1]{RS06}, restriction induces an isomorphism $\Cl(W) \xrightarrow{\simeq} \Cl(T)$. 
Since $P$ and $X$ are smooth, their class groups coincide with their Picard groups, so $\Pic(P) \xrightarrow{\simeq} \Pic(X)$.
Since $H^{1}(X, \CO_{X})=0$, so  $\Pic^{0}(X)=0$.
By blow-up formula, we have
$$
\NS(X)_{\QN}=\QN f \oplus \QN H \oplus \QN E_{0} \oplus \QN E_{1},
$$
where $f$ is the pullback of $\CO_{\PB^{1}}(1)$ from the first factor (and we suppress pullbacks of $H, E_{0}, E_{1}$ from the notation).

To determine $\mathscr{Z}(X)$, let $D = af + xH + yE_{0} + zE_{1} \in \NS(X)_{\QN}$ and note that 
$[X]=2f+4H-2E_{0}-2E_{1}$ in $\NS(P)_{\QN}$. 
On $B$, the triple intersections satisfy $H^{3} = E_{0}^{3} = E_{1}^{3} = 1$, while all mixed triple products among $H, E_{0}, E_{1}$ vanish.
Let $\widetilde D$ be a lift of $D$ to $P$.
Since the restriction map on divisor class is surjective, by the projection formula, we get $D^{2} \equiv 0$ in $N^{2}(X)_{\QN}$ if and only if $ \widetilde D^{2} \cdot M \cdot [X] = 0$ on $P$ for every $M \in \NS(P)_{\QN}$.
In particular, taking $M = f$, $H$, $E_{0}$ and $E_{1}$, we obtain four equations
$$
\begin{cases}
2x^{2} = y^{2} + z^{2}, \\
x(x + 4a) = 0, \\
y(y - 2a) = 0, \\
z(z - 2a) = 0.
\end{cases}
$$
If $x \neq 0$, the last three equations imply $x=-4a$ and $y, z\in \{0,2a\}$. 
Since $32a^{2} =2x^{2}=y^{2}+z^{2}\leq 8a^{2}$, this contradicts the first equation. 
Hence, we have $x = 0$ and the first equation gives $y = z = 0$. 
Conversely, since $f$ is pulled back from $\PB^{1}$, we derive $f^{2} \equiv 0$ and thus $\mathscr{Z}(X)= \QN\langle f\rangle$, 

On the other hand, let $\pi_{Y}:Y \rightarrow \PB^{1}$ and $\delta_{Y}: Y \rightarrow \PB^{1}_{[s:t]}$ be the natural projections. 
Set $\mathfrak{f}_{Y} = c_{1}\bigl(\pi_{Y}^{\ast}\CO_{\PB^{1}}(1)\bigr)$ and $\mathfrak{g}_{Y} = c_{1}\bigl(\delta_{Y}^{\ast}\CO_{\PB^{1}_{[s:t]}}(1)\bigr)$.
Since both classes are pulling back from curves, we have $\mathfrak{f}_{Y}, \mathfrak{g}_{Y}\in \mathscr{Z}(Y)$. 

Note that each fiber of $\pi_{Y}$ is the preimage under $\rho^{+}$ of the zero locus of a section of $\CO_{W_{0}}(2,2)$. Since $\CO_{W_{0}}(2,2)$ is ample, this zero locus is nonempty. 
Hence $\pi_{Y}$ is surjective and thus $\mathfrak{f}_{Y} \neq 0$.
Moreover, along either exceptional curve $C_{i}^{+}$, the projection $\pi_{Y}$ is constant whereas $\delta_{Y}|_{C_{i}^{+}} : C_{i}^{+} \rightarrow \PB^{1}_{[s:t]}$ is an isomorphism, giving
$$
\mathfrak{f}_{Y} \cdot C_{i}^{+} = 0, \;\; \mathfrak{g}_{Y} \cdot C_{i}^{+} = 1.
$$
Consequently, $\mathfrak{f}_{Y}$ and $\mathfrak{g}_{Y}$ are linearly independent in $\NS(Y)_{\QN}$, thus $\dim_{\QN} \langle \mathscr{Z}(Y) \rangle \geq 2$. Since any isomorphism $X \cong  Y$ would induce a linear isomorphism $\NS(X)_{\QN} \xrightarrow{\simeq} \NS(Y)_{\QN}$ mapping $\mathscr{Z}(X)$ onto $\mathscr{Z}(Y)$, we conclude that $X \not\cong  Y$.
\end{proof}

\section{Proof of the main theorem}\label{proof-sec-mainthm}

This section is devoted to the proof of Theorem \ref{mainthm}.
Following the notation in Section \ref{Atiyah-flop-section}, we will first construct a spherical object of rank zero on $X$ satisfying \eqref{target-eq}. 
Let $\pi: X \rightarrow \PB^{1}$ be the projection onto the first factor, let $D = C_{1}$ be one of the two flopping curves on $X$ and let $F=\pi^{-1}(q_{1})$ be the fiber of $\pi$ containing $D$, so that $f=[F]$. 

We denote the defining equation of $T \subset \PB^{1} \times W_{0}$ in homogeneous coordinates $[z_{0}:z_{1}]$ on $\PB^{1}$ as
$$
z_{0}^{2}\sigma_{0} + z_{0}z_{1}\sigma_{1} + z_{1}^{2}\sigma_{2} = 0, \;\; \sigma_{0}, \sigma_{1}, \sigma_{2} \in H^{0}(W_{0}, \CO_{W_{0}}(2,2)).
$$
Since $T \in |\mathcal{L}|$ is general, the sections $\sigma_{0}$, $\sigma_{1}$, $\sigma_{2}$ are general in $H^{0}(W_{0}, \CO_{W_{0}}(2,2))$. 
Since $\CO_{W_{0}}(2,2)$ is globally generated and ample, by Bertini's theorem,  their common zero locus $Z(\sigma_{0}, \sigma_{1}, \sigma_{2}) \subset W_{0}$ is smooth of dimension zero, contained in the smooth locus $W_{0} \setminus \{o\}$.
Furthermore, by \eqref{minusKB-eq}, we have 
$$
\int_{W_{0}} c_{1}\bigl(\CO_{W_{0}}(2,2)\bigr)^{3} = (-K_{B})^{3}=(4H-2E_{0}-2E_{1})^{3}= 48.
$$
Thus, $Z(\sigma_{0}, \sigma_{1}, \sigma_{2})$ contains $48$ distinct reduced points.
Choose one point $p \in Z(\sigma_{0}, \sigma_{1}, \sigma_{2})$. 
Since $p \neq o$ and $\mathrm{id}_{\PB^1}\times\rho : P\rightarrow W$ is an isomorphism over $\PB^{1} \times (W_{0} \setminus \{o\})$, the curve $\PB^{1} \times \{p\} \subset T$ lifts uniquely to a section $C \subset X$ of $\pi$ disjoint from $D \subset E$. 
From now on, we fix such a section $C \subset X$ of $\pi$.

Moreover, by transversality  at $p$, the differentials $d\sigma_{0}(p), d\sigma_{1}(p), d\sigma_{2}(p)$ form a basis of the cotangent space $T_{p}^{\ast}W_{0}$ under a local trivialization of $\CO_{W_{0}}(2,2)$ near $p$. 
Consequently, the normal bundle sequence for $C \subset X \subset P$ as follows:
$$
\xymatrix@C=4em{
0 \ar[r] &  N_{C/X} \ar[r] &  \CO_{C}^{\oplus 3} \ar[r]^{\ (z_{0}^{2},\, z_{0}z_{1},\, z_{1}^{2})\ } & \CO_{C}(2) \ar[r] & 0,}
$$
where $N_{C/P} \cong  \CO_{C} \otimes T_{p}W_{0} \cong  \CO_{C}^{\oplus 3}$. 
Since the evaluation map $H^{0}(C, \CO_{C}^{\oplus 3}) \rightarrow H^{0}(C, \CO_{C}(2))$ is an isomorphism, we have $H^{0}(C, N_{C/X}) = 0$.
Therefore, $N_{C/X}$ is a rank-two vector bundle on $C \cong \PB^{1}$ of degree $-2$. By Grothendieck's splitting theorem, $N_{C/X} \cong  \CO_{\PB^{1}}(-1)^{\oplus 2}$. 
Since $\CO_{X}(F) \cong  \pi^{\ast}\CO_{\PB^{1}}(1)$, we obtain
\begin{equation}\label{fiber-eq}
f^{2} = 0, \;\; f \cdot [D] = 0, \;\; \int_{X} f[C] = 1.
\end{equation}

Now we can construct a spherical object as we wanted.

\begin{lem}\label{spherical-lem}
There exists a spherical object $\SO \in \DC(X)$ satisfying \eqref{target-eq} with $f = [F]$ and $\gamma=[C]-[D]$.
\end{lem}

\begin{proof}
Since $H^{0}(X,\CO_{X})= H^{3}(X,\CO_{X})=\CN$ and $H^{1}(X,\CO_{X})=H^{2}(X,\CO_{X})=0$, so all line bundles on are spherical; in particular, $\CO_{X}$ and $\CO_{X}(F)$ are spherical. 
Since both $C$ and $D$ are smooth rational curves  in $X$ with normal bundles isomorphic to $\CO_{\PB^{1}}(-1)^{\oplus 2}$, by Example \ref{Ext-eq-ex}, the torsion sheaves $\CO_{D}$ and $\CO_{C}(-1)$ are spherical.
Since shifts and autoequivalences preserve sphericity, so $\mathcal{U}=T_{\CO_{X}(F)}(\CO_{D})[-1]$ and $\mathcal{V}=T_{\CO_{X}}(\mathcal{U})$ are spherical objects.
Then, we define our spherical object 
$$
\SO:=T_{\mathcal{V}}(\CO_{C}(-1)).
$$
Hence, by \eqref{fiber-eq}, it suffices to show $\ch_{\leq 2}(\SO)=(0,f,[C]-[D])$.

Next we begin with by determining the $K$-theory classes of these spherical objects via \eqref{twiST01-eq1}. 
Since $D$ lies in the fiber $F$, so $\CO_{X}(F)|_{D} \cong  \CO_{D}$ and 
hence $\chi(\CO_{X}(F), \CO_{D})=1$. 
By\eqref{twiST01-eq1}, we have
\begin{equation}\label{U-A-tri}
[\mathcal{U}]=-[T_{\CO_{X}(F)}(\CO_{D})]=[\CO_{X}(F)]-[\CO_{D}] \in K_{0}(X)
\end{equation} 
On $P$, twisting the Koszul resolution of $\CO_{X}$ by $\CO_{\PB^{1}}(1) \boxtimes \CO_{B}$ gives the exact sequence
\begin{equation}\label{pushout-A-SES}
\xymatrix@C=0.5cm{
0 \ar[r] & \CO_{\PB^{1}}(-1) \boxtimes \omega_{B} \ar[r] & \CO_{\PB^{1}}(1) \boxtimes \CO_{B} \ar[r] & i_{\ast}\CO_{X}(F) \ar[r] & 0,
}
\end{equation}
where $i: X \hookrightarrow P$ is the inclusion. 
Since $\chi(\PB^{1},\CO_{\PB^{1}}(-1)) = 0$, $\chi(\PB^{1},\CO_{\PB^{1}}(1))=2$ and $\chi(B,\CO_{B})=1$, it follows form K\"{u}nneth formula that $\chi(P, \CO_{\PB^{1}}(-1) \boxtimes \omega_{B}) = 0$ and $\chi(P, \CO_{\PB^{1}}(1) \boxtimes \CO_{B}) = \chi(\PB^{1}, \CO_{\PB^{1}}(1)) \cdot \chi(B, \CO_{B}) = 2$.
Hence, by \eqref{pushout-A-SES}, we deduce $\chi(X, \CO_{X}(F))=\chi(P,i_{\ast}\CO_{X}(F)) = 2$. 
By \eqref{U-A-tri}, we obtain
$
\chi(X,\mathcal{U})=\chi(X,\CO_{X}(F))-\chi(X,\CO_{D})=1.
$
Thus, by \eqref{twiST01-eq1}, we get 
\begin{equation}\label{V-spherical-eq}
[\mathcal{V}] = [\CO_{X}(F)]-[\CO_{D}]-[\CO_{X}].  
\end{equation}
Since $C$ is a section of $\pi$, we have $\CO_{X}(F)|_{C} \cong  \CO_{C}(1)$.
As $C\cap D = \emptyset$, we obtain $\chi\bigl(\CO_{D}, \CO_{C}(-1)\bigr)=0$.
Hence, by \eqref{V-spherical-eq}, we have
$\chi(\mathcal{V}, \CO_{C}(-1))= -1$.
Then, by \eqref{V-spherical-eq}, it follows from  \eqref{twiST01-eq1} that
\begin{equation}\label{SO-class-eq}
[\SO]=[\CO_{C}(-1)]+[\mathcal{V}]=[\CO_{C}(-1)]+[\CO_{X}(F)]-[\CO_{D}] - [\CO_{X}].
\end{equation}
By Grothendieck--Riemann--Roch Theorem, for any smooth curve $\jmath: Z \hookrightarrow X$ and line bundle $M$ on $Z$, the Chern characters are $\ch_{i}(\jmath_{\ast}M)=0$ for $i< 2$ and $\ch_{2}(\jmath_{\ast}M)=[Z]$.
By \eqref{fiber-eq}, we obtain $\ch(\CO_{X}(F))-\ch(\CO_{X})= e^{f} - 1=f$.
Thus, by \eqref{SO-class-eq}, we get
$\ch_{\leq 2}(\SO)=(0,f,[C]-[D])$.
\end{proof}

We are now in the postion to complete the proof of Theorem \ref{mainthm}.

\begin{proof}[Proof of Theorem \ref{mainthm}]
We first consider $d=3$ and the common blow-up $\widetilde{X}=\mathrm{Bl}_{C_{1} \sqcup C_{2}} X \cong  \mathrm{Bl}_{C_{1}^{+} \sqcup C_{2}^{+}} Y$ of the simultaneous Atiyah flop \eqref{atiyahflop-eq}.
Let $q: \widetilde{X} \rightarrow X$ and $p: \widetilde{X} \rightarrow Y$ be blow-up morphisms.
By \cite[Theorem 3.9]{BO95} or \cite[Theorem 1]{BFR22}, the Fourier--Mukai functor
$$
\Psi = Rp_{\ast}Lq^{\ast} :  \DC(X) \xrightarrow{\ \simeq  \ } \DC(Y)
$$
is an equivalence of triangulated categories with the kernel $\CE = Rj_{\ast}\CO_{\widetilde{X}}$, where $j=(q, p):  \widetilde{X} \rightarrow X \times Y$; see also \cite[Proposition 11.23]{Huy06}. 
Note that the kernel $\CE = Rj_{\ast}\CO_{\widetilde{X}}$ is supported on  the three-dimensional subvariety $j(\widetilde{X})\subset X \times Y$, where $j(\widetilde{X})$ is the closure of the graph of the Atiyah flop. 
In particular, by \eqref{preserve-eq}, $\Psi^{\CH}$ preserves the codimension filtration. 
Moreover, by Grothendieck--Riemann--Roch theorem, we have $\Mv_{3}(\CE)=j_{\ast}[\widetilde{X}]$.
Thus, by \cite[Theorem 0.1]{LLW10}, the graph closure $j(\widetilde{X})$ induces an isomorphism $\mathfrak{h}(X) \cong  \mathfrak{h}(Y)$ of Chow motives.

Let $\SO$, $f$ and $C$ be as in Lemma \ref{spherical-lem}.
Now consider the spherical twist $T_{\SO}$ associated to the spherical object $\SO \in \DC(X)$.
Let $\CP \in \DC(X \times Y)$ be the Fourier--Mukai kernel of the equivalence $\Phi:=\Psi \circ T_{\SO}$. 
Then, for any line bundles $L \in \Pic(X)$ and $M \in \Pic(Y)$, set $\ell = c_{1}(L)$ and $m = c_{1}(M)$. 
By Lemma \ref{obstruction-lem} and \eqref{preserve-eq}, we get
\begin{equation}\label{missing-eq}
e^{m} \Phi_{\CP}^{\CH}(e^{\ell} f) = e^{m} \Psi^{\CH}\bigl(e^{\ell} f-\Mv(\SO)\bigr) \in \CH^{\geq 2}(Y).
\end{equation}
Thus, by \eqref{middle-eq}, we have $\Mv_{L, M}(\CP)_{\ast} f=\pr_{\CH^{1}(Y)} (e^{m} \Phi_{\CP}^{\CH}(e^{\ell} f))=0$ for any line bundles $L \in \Pic(X)$ and $M \in \Pic(Y)$. 
Since $\int_{X} f[C] = 1$, the class $f \neq 0$ in $\CH^{1}(X)_{\QN}$.
Hence, any correspondence $\Mv_{L, M}(\CP)_{\ast}$ can not be an isomorphism of Chow motives. 
By Lemma \ref{distinct-lem}, we obtain $X \not\cong Y$ and this proves Theorem \ref{mainthm} in dimension $d=3$.

Next, for $d>3$ and let $n:= d-3\geq 1$.
Set $X_{d}:= X \times \PB^{n}$, $Y_{d}:= Y \times \PB^{n}$ and $\CP_{d}:= \CP \boxtimes \Delta_{\ast}\CO_{\PB^{n}}$, where $\Delta: \PB^{n} \hookrightarrow \PB^{n}\times \PB^{n}$ is the diagonal.
Since both the Fourier--Mukai functors $\Phi_{\CP}: \DC(X)\xrightarrow{\simeq}\DC(Y)$ and $\Phi_{\Delta_{\ast}\CO_{\PB^{n}}}:\DC(\PB^{n})\xrightarrow{\simeq}\DC(\PB^{n})$ are equivalence, we obtain the following equivalence
$$
\Phi_{\CP_{d}}: \DC(X_{d}) \xrightarrow{\ \simeq \ } \DC(Y_{d}).
$$
Since $\Pic(X\times \PB^{n})\cong \Pic(X)\oplus \Pic(\PB^{n})$ and $\Pic(Y\times \PB^{n})\cong \Pic(Y)\oplus \Pic(\PB^{n})$, any line bundles $L_{d}\in \Pic(X_{d})$ and $M_{d}\in \Pic(Y_{d})$ can be uniquely written as 
$$
L_{d}=L \boxtimes \CO_{\PB^{n}}(a) \textrm{ and } M_{d} = M \boxtimes \CO_{\PB^{n}}(b)
$$ 
for some $L \in \Pic(X)$, $M \in \Pic(Y)$ and $a, b \in \ZN$. 
Set $\ell=c_{1}(L)$, $m=c_{1}(M)$ and $h=c_{1}(\CO_{\PB^{n}}(1))$, $f_{d}:= f \boxtimes 1 \in \CH^{1}(X_{d})_{\QN}$.
Since the Fourier--Mukai transforms on Chow groups are compatible with exterior products, we derive
\begin{equation*}
e^{c_{1}(M_{d})} \Phi_{\CP_{d}}^{\CH}\bigl(e^{c_{1}(L_{d})} f_{d}\bigr)
= \bigl(e^{m} \Phi_{\CP}^{\CH}(e^{\ell} f)\bigr) \boxtimes e^{(a+b)h}.
\end{equation*}
Thus, by \eqref{missing-eq} and \eqref{middle-eq}, we have $\Mv_{L_{d}, M_{d}}(\CP_{d})_{\ast} f_{d} = 0$. 
Since $\int_{X_{d}} f_{d} \cdot [C \times \{q\}]=1$ for any point $q \in \PB^{n}$, we have $f_{d}\neq 0$ in $\CH^{1}(X_{d})_{\QN}$.
Thus, $\Mv_{L_{d},M_{d}}(\CP_{d})_{\ast}$ can not be an isomorphism.

Finally, since $\omega_{X} \cong  \CO_{X}$ and $\omega_{Y} \cong  \CO_{Y}$, the canonical bundles of $X_{d}$ and $Y_{d}$ satisfy $\omega_{X_{d}} \cong  \mathrm{pr}_{1}^{\ast}\CO_{\PB^{n}}(-n-1)$ and $\omega_{Y_{d}} \cong  \mathrm{pr}_{2}^{\ast}\CO_{\PB^{n}}(-n-1)$, where $\pr_{1}$ and $\pr_{2}$ are the projections onto $\PB^{n}$. 
Suppose that there exists an isomorphism $\phi:X_{d} \xrightarrow{\simeq}  Y_{d}$.
Hence, we derive $\phi^{\ast}\omega_{Y_{d}}^{-1}\cong \omega_{X_{d}}^{-1}$.
Since the complete anti-canonical morphisms of $X_{d}$ and $Y_{d}$ are the projections onto $\PB^{n}$ composed with the $(n+1)$-tuple Veronese embedding of $\PB^{n}$, there exists an automorphism $\mathfrak{a}$ of $\PB^{n}$ such that $\pr_{2}\circ \phi=\mathfrak{a} \circ \pr_{1}$.
For any closed point $z\in \PB^{n}$, the restriction of $\phi$ to the fiber $X\times \{z\}$ implies an isomorphism $X\times \{z\} \rightarrow Y\times \{\mathfrak{a}(z)\}$.
Thus, $X\cong Y$, a contradiction with Lemma \ref{distinct-lem}.
Therefore, we get that $X_{d}$ is not isomorphic to $Y_{d}$. 
On the other hand, since $\mathfrak{h}(X)\cong \mathfrak{h}(Y)$, by K\"unneth formula, we conclude $\mathfrak{h}(X_{d}) \cong  \mathfrak{h}(Y_{d})$.
\end{proof}

\begin{rem}\label{iso-ch-not-alg}
For the two Calabi--Yau threefolds $X$ and $Y$, their graded rational Hodge algebras are not isomorphic and  so are their rational Chow motives as algebra objects.
If  there is such an isomorphism $\varrho: H^{\ast}(X,\QN) \xrightarrow{\simeq} H^{\ast}(Y,\QN)$,
then its  degree-$2$ component $\varrho_{2}$ is an isomorphism of Hodge structures. 
By Lefschetz $(1,1)$-theorem, $\varrho_{2}: \NS(X)_{\QN}\xrightarrow{\simeq}\NS(Y)_{\QN}$.
Hence,  there is $\lambda \in \QN\setminus \{0\}$ such that
$\int_{Y} \varrho_{2}(D)^{2} \varrho_{2}(E)= \lambda \int_{X} D^{2}E$, $D,E \in\NS(X)_{\QN}$.
Thus, $ \varrho_{2}(\mathscr{Z}(X))=\mathscr{Z}(Y)$, contradicts Lemma \ref{distinct-lem}.
\end{rem}


\end{document}